\documentclass[11pt,a4paper,oneside,english]{amsart}

\usepackage[hmargin=1.2in,vmargin=1.06in]{geometry}
\usepackage[T1]{fontenc}
\usepackage{lmodern}
\usepackage[english]{babel}
\usepackage{amsmath,amssymb,amsthm}
\usepackage{indentfirst}
\usepackage[colorlinks,linkcolor=blue,citecolor=blue,urlcolor=blue]{hyperref}
\hypersetup{pdftitle={Curvature estimates and convexity of entire graphical translating solitons},
 pdfsubject={Research draft in differential geometry},
 pdfkeywords={Mean curvature flow, translating soliton, convexity, curvature estimate}}
\allowdisplaybreaks[2]
\numberwithin{equation}{section}

\theoremstyle{plain}
\newtheorem{thm}{Theorem}[section]
\newtheorem{lem}[thm]{Lemma}
\newtheorem{prop}[thm]{Proposition}

\theoremstyle{remark}

\newcommand{\R}{\mathbf R}
\newcommand{\di}{\operatorname{div}}
\begin{document}

\title[Curvature estimates and convexity of translating graphs]{Curvature estimates and convexity of entire graphical translating solitons}

\author{Entao Zhao}
\address{Center of Mathematical Sciences, Zhejiang University,
             Hangzhou,  310027, People's Republic of China}
\email{zhaoet@zju.edu.cn}


\begin{abstract}
We prove that every entire graphical translating soliton for the mean curvature flow in dimensions three and four is convex, answering a question of del Pino and Wei in these dimensions. The key ingredient is a uniform bound for the ratio of the norm of the second fundamental form to the mean curvature, obtained by combining pointwise curvature estimates with weighted space-time integral estimates.
\end{abstract}

\maketitle

\section{Introduction}

Let $X\colon M^n\longrightarrow\R^{n+1}$ be an oriented hypersurface with unit normal $\nu$. We denote by $h$ and $H$ the second fundamental form and its trace, respectively. We use the convention $\Delta X=H\nu$. The hypersurface $M$ is called a translating soliton if there is a nonzero constant vector $V$ such that
\[
 H\nu=V^\perp .
\]
The parametrization $X(p,t)=X(p)+tV$ has constant velocity $V$. Its normal component is $V^\perp=H\nu$, so $M_t=M+tV$ evolves by mean curvature flow for all $t\in\R$. 

Assume $M$ is an entire graph over the hyperplane orthogonal to $V$. After a rotation and a dilation, we may assume that $V=e_{n+1}$. Let $u\colon\R^n\longrightarrow\R$ be the defining function of $M$. With respect to the upward unit normal, we have
\[
 H=\langle V,\nu\rangle=\frac{1}{\sqrt{1+|Du|^2}}>0.
\]
Thus the translating soliton equation is equivalent to
\begin{equation}\label{eq:graph}
 \left(\delta_{ij}-\frac{u_i u_j}{1+|Du|^2}\right)u_{ij}=1 .
\end{equation}

Wang \cite[p.~1237]{Wang} asked whether every entire translating graph in $\R^3$ is convex. Del Pino and Wei \cite[Section 5, Problem (B)]{delPinoWei} posed the corresponding question in arbitrary dimensions. For $n=2$, Spruck and Xiao \cite[Theorem 1.1]{SpruckXiao} proved that every complete immersed two-sided translating soliton in $\R^3$ with nonnegative mean curvature is convex. For $n\geqslant3$, Wang \cite{Wang} constructed entire convex translating graphs that are not rotationally symmetric. Hoffman, Ilmanen, Mart\'in and White \cite[Corollary~8.2]{HIMW} subsequently constructed an $(n-2)$-parameter family of pairwise noncongruent entire translating graphs in $\R^{n+1}$.
Spruck and Sun \cite{SpruckSun} proved convexity under the assumption of uniform two-convexity. Xie and Yu \cite{XieYu} obtained convexity under the pointwise condition $\kappa_1+\kappa_2>0$, where $\kappa_1\leqslant\cdots\leqslant\kappa_n$ are the principal curvatures of $M$. Choi, Haslhofer and Hershkovits \cite{CHH} classified the noncollapsed translating solitons in $\R^4$.

In 2011, del Pino and Wei \cite[Theorem~5]{delPinoWei} announced the existence of nonconvex entire translating graphs for every $n\geqslant8$. D\'avila, del Pino and Wei \cite{DavilaDelPinoWei} presented the full proof in 2026.  
In this paper, we give an affirmative answer to the question of del Pino and Wei in dimensions three and four.
\begin{thm}\label{thm:analytic}
Let $n=3$ or $4$ and let $u\in C^\infty(\R^n)$ be a solution of \eqref{eq:graph}. Then the graph $M$ of $u$ is convex. In particular, $D^2u\geqslant0$ and $|h|\leqslant H$ on $M$.
\end{thm}

We reduce the proof to the curvature estimate
\begin{equation}\label{eq:goal}
 \sup_M\frac{|h|}{H}<\infty .
\end{equation}
Indeed, the translating flow is ancient and mean convex. By Lemma~\ref{lem:area}, the flow has finite entropy. Moreover, \eqref{eq:goal} implies bounded curvature since $H\leqslant1$. The convexity theorem of Lee, Naff and Zhu \cite[Theorem~1.3]{LeeNaffZhu} then applies. For $n=2$, we obtain by the same argument another proof of the convexity of entire translating graphs in $\R^3$ \cite{SpruckXiao}.

The difficulty in proving \eqref{eq:goal} is that $\inf_M H=0$. Indeed, integrating the divergence form of \eqref{eq:graph} over a ball of radius $R$ in the base, we obtain $\inf_M H\leqslant n/R$. We first show that $|h|$ must also be small where $H$ is small. In Section~\ref{sec:power}, we use the one-sided area estimate of Lemma~\ref{lem:stability} to prove a local flatness criterion (Lemma~\ref{lem:flat}) independent of the translation speed. Applying this criterion after rescaling, we obtain $|h|\leqslant CH^\gamma$ for some $0<\gamma<1$ (Proposition~\ref{prop:power}).

This power bound alone does not control $|h|/H$. Its role is to control a logarithmic term in the weighted space-time estimate of Section~\ref{sec:ratio}, localized to $\{|h|>KH\}$. In Section~\ref{sec:proof}, we show that this region is empty for sufficiently large $K$. In dimension four the space-time bound still grows with the radius $R$. Integrating along translating trajectories for a time of order $R$ yields an extra factor of $R^{-1}$ in the estimate on a single time slice.

After completing this paper, we learned that Chow and Zhu \cite[Theorem~1.1]{ChowZhu} had proved convexity for $2\leqslant n\leqslant7$. We obtained the result in dimensions three and four independently. Chow and Zhu establish cylindrical asymptotics by studying backward limits and excluding a multiplicity-two hyperplane. Our proof uses direct curvature estimates.

In a companion paper \cite[Theorem~1.1]{Zhao57}, we prove convexity in dimensions five through seven by establishing \eqref{eq:goal} in that range. The proof uses the same speed-independent area and variation estimates from Section~\ref{sec:prelim}. In place of the large-scale decay argument, it uses curvature normalization and logarithmic truncation to obtain a stable stationary limit supported on parallel hyperplanes.

\section{Preliminaries}\label{sec:prelim}

Let $g$ be the induced metric on $M$ and let $\{e_i\}_{i=1}^n$ be a local orthonormal frame. We write
\[
 h_{ij}=h(e_i,e_j)=\langle\overline\nabla_{e_i}e_j,\nu\rangle,\quad
 H=\sum_i h_{ii},\quad |h|^2=\sum_{i,j}h_{ij}^2,
\]
where $\overline\nabla$ denotes the Euclidean connection on $\R^{n+1}$. Using $g$, we also regard $h$ as an endomorphism. Thus $(h^2)_{ij}=\sum_k h_{ik}h_{kj}$ in an orthonormal frame. For the graph $X(x)=(x,u(x))$ translating with velocity $e_{n+1}$, put $X_i=\partial_iX$. Then
\begin{equation}\label{eq:graph-forms}
 g(X_i,X_j)=\delta_{ij}+u_i u_j,\quad
 h(X_i,X_j)=\frac{u_{ij}}{\sqrt{1+|Du|^2}}=H u_{ij}.
\end{equation}
Since $H>0$, the graph is convex if and only if $D^2u\geqslant0$. It is properly embedded and complete, since projection onto the base is a diffeomorphism and the induced metric dominates the Euclidean metric of the base.

Since $0<H\leqslant\sqrt n\,|h|$, the function $|h|$ is positive and smooth. Unless otherwise indicated, $\nabla$ and $\Delta$ are taken with respect to $g$. We use the summation convention. Unless otherwise specified, $c$ and $C$ denote positive constants which may change from line to line.

In this section, write $V=c_0e$, where $e$ is a unit vector and $c_0=|V|>0$ is the constant speed. We denote by $K_t$ the closed region above the graph in the direction $e$. Its outer normal is $N=-\nu$, where $\langle\nu,e\rangle>0$. Let $\mu_t=\mathcal H^n\llcorner M_t$ denote the area measure of $M_t$.
We write $B_r(p)$ for the open ball of radius $r$ centered at $p$ in the ambient Euclidean space $\R^{n+1}$.

For a flow starting from a compact mean-convex set $K$, White \cite[Theorems~3.5 and~3.8]{White2000} used one-sided minimization to bound the area of each time slice in a ball $B\subset K$ by $|\partial B|$.
For an entire translating graph, the same estimate holds in every ambient ball by the divergence theorem.

\begin{lem}\label{lem:area}
For every entire translating graph as above, every $p\in\R^{n+1}$ and $r>0$, we have
\begin{equation}\label{eq:area}
 \mu_t(B_r(p))\leqslant |\partial B_r(p)|.
\end{equation}
\end{lem}

\begin{proof}
Choose coordinates $Y=(x,z)\in\R^n\times\R$ with $e=e_{n+1}$, so that $M_t$ is the graph of $u_t(x)=u(x)+c_0t$. Extend $N$ and $H$ along lines parallel to $e$. Then
\[
 N(x,z)=\frac{(Du_t(x),-1)}{\sqrt{1+|Du_t(x)|^2}},\quad
 \di N=\di_x\!\left(\frac{Du_t}{\sqrt{1+|Du_t|^2}}\right)
 =H=\frac{c_0}{\sqrt{1+|Du_t|^2}} .
\]
Here $\di_x$ is the Euclidean divergence in the base variables. Let $\eta\in C_c^1(\R^{n+1})$ be nonnegative. The region $K_t^c$ lies below the graph, so its outer unit normal along $M_t$ is $-N$. Applying the divergence theorem to $\eta N$ and using the product rule, we obtain
\begin{align*}
 -\int_{M_t}\eta\,d\mu_t
 &=\int_{M_t}\eta N\cdot(-N)\,d\mu_t
 =\int_{K_t^c}\di(\eta N)\,dY\\
 &=\int_{K_t^c}(D\eta\cdot N+\eta H)\,dY .
\end{align*}
One may truncate $K_t^c$ by a large ball since $\eta$ has compact support and the flux through the added boundary vanishes. Since $|N|=1$ and $H>0$, we obtain
\[
 \int_{M_t}\eta\,d\mu_t\leqslant\int_{K_t^c}|D\eta|\,dY
 \leqslant\int_{\R^{n+1}}|D\eta|\,dY .
\]

For $\varepsilon>0$, take $\eta_\varepsilon(Y)=\chi_\varepsilon(|Y-p|)$, where $\chi_\varepsilon$ is smooth and nonincreasing, equals one on $[0,r]$, and equals zero on $[r+\varepsilon,\infty)$. Using polar coordinates about $p$, we have
\begin{align*}
 \mu_t(B_r(p))
 &\leqslant \int_{M_t}\eta_\varepsilon\,d\mu_t
 \leqslant \int_{\R^{n+1}}|D\eta_\varepsilon|\,dY\\
 &=\int_r^{r+\varepsilon}(-\chi_\varepsilon'(s))|\partial B_s(p)|\,ds
 \leqslant |\partial B_{r+\varepsilon}(p)|.
\end{align*}
The last inequality uses $\int_r^{r+\varepsilon}(-\chi_\varepsilon'(s))\,ds=1$. The estimate \eqref{eq:area} follows by letting $\varepsilon\downarrow0$.
\end{proof}

It follows from \eqref{eq:area} that the translating flow has finite entropy. Indeed, decompose the hypersurface into its intersection with $B_r(y)$ and the annuli $B_{2^{j+1}r}(y)\setminus B_{2^jr}(y)$, $j\geqslant0$. Then
\begin{equation}\label{eq:gauss}
 (4\pi r^2)^{-n/2}\int_{M_t}e^{-|X-y|^2/(4r^2)}\,d\mu_t
 \leqslant C_n\left(1+\sum_{j=0}^\infty 2^{n(j+1)}e^{-4^j/4}\right).
\end{equation}
The right-hand side is independent of $y$, $r$, $c_0$ and $t$.

We shall also need the following one-sided area estimate. Its constants are independent of the speed of translation.

\begin{lem}\label{lem:stability}
Let $U\Subset M$ be a portion of a translated, rotated or dilated entire translating graph. Suppose that $|h|\leqslant B$ in $U$. If $0\leqslant\varphi\leqslant B$ is Lipschitz with compact support in $U$, then, for $0<s<s_0(B)$,
\begin{equation}\label{eq:almost-stability}
 \int_U (|h|^2-H^2)\varphi^2
 \leqslant (1+Cs)\int_U|\nabla\varphi|^2
       +\frac{2}{s}\int_U H\varphi+Cs\,|U|,
\end{equation}
where $C=C(n,B)$ and $|U|$ denotes area.
\end{lem}

\begin{proof}
First let $\varphi$ be smooth. We may apply Stokes' theorem on a smooth domain compactly contained in $U$ and containing the support of $\varphi$, since the variation is stationary off this support. Extend the outer unit normal $N=-\nu$ as in Lemma \ref{lem:area} and define the $n$-form
\[
 \Omega=\iota_N d\mathrm{vol}_{\R^{n+1}},
\]
where $\iota_N$ denotes contraction with $N$. Then
\[
 d\Omega=(\di N)\,d\mathrm{vol}_{\R^{n+1}}.
\]
L.~Wang \cite[Lemma~2.2]{LuWang2011} uses the extended unit normal and Stokes' theorem in a similar way to estimate the area of graphical self-shrinkers.
Orient $U$ so that $X^*\Omega=d\mu$ and use the product orientation on $[0,s]\times U$ with the time variable first. For the homotopy $\Psi(t,x)=X(x)+t\varphi(x)N(x)$, we have
\[
 \Psi^*d\Omega=\big((\di N)\circ\Psi\big)\,\varphi\det(I+t\varphi h)\,dt\wedge d\mu .
\]
Indeed, choose a positively oriented orthonormal principal frame $e_1,\ldots,e_n$ at $x$, with principal curvatures $\kappa_1,\ldots,\kappa_n$. Since $\overline\nabla_{e_i}N=\kappa_i e_i$, we have
\[
 d\Psi(e_i)=(1+t\varphi\kappa_i)e_i+t\,e_i(\varphi)N.
\]
Since $\partial_t\Psi=\varphi N$, every term containing a normal component $t\,e_i(\varphi)N$ vanishes by the alternating property of the determinant. Hence, by our choice of orientation,
\[
\begin{aligned}
 &\det\bigl(\partial_t\Psi,d\Psi(e_1),\ldots,d\Psi(e_n)\bigr)\\
 &\quad=\varphi\prod_{i=1}^n(1+t\varphi\kappa_i)
 =\varphi\det(I+t\varphi h).
\end{aligned}
\]
The product $\prod_{i=1}^n(1+t\varphi\kappa_i)$ is the Jacobian of the normal map $(r,x)\mapsto X(x)+rN(x)$ at $r=t\varphi(x)$ (see Weyl \cite[Section~2, pp.~463--464]{Weyl1939}).
Since $0\leqslant t\leqslant s$, $0\leqslant\varphi\leqslant B$, and $|\kappa_i|\leqslant|h|\leqslant B$, each eigenvalue satisfies $1+t\varphi\kappa_i\geqslant1-sB^2$. Thus, if $sB^2<1/2$, we have $\det(I+t\varphi h)>0$. Since $\di N=H>0$ and $\varphi\geqslant0$, the pullback formula implies that $\Psi^*d\Omega\geqslant0$.
Write $X_s=\Psi(s,\cdot)$. Since $\varphi$ vanishes near $\partial U$, we have $\partial_t\Psi=0$ there, so the integral over the lateral boundary vanishes. By Stokes' theorem,
\[
 \int_U X_s^*\Omega-\int_U X^*\Omega
 =\int_{[0,s]\times U}\Psi^*(d\Omega)\geqslant0.
\]
Let $N_s$ be the oriented unit normal along $X_s$, and let $J_s$ be the area Jacobian of $X_s$. By the definition of $\Omega$,
\[
 X_s^*\Omega=\langle N\circ X_s,N_s\rangle J_s\,d\mu\leqslant J_s\,d\mu,
\]
since both normals have unit length. On the original graph $X^*\Omega=d\mu$, so
\[
 \int_U J_s\,d\mu\geqslant\int_U X_s^*\Omega
 \geqslant\int_U X^*\Omega=|U|.
\]
This argument allows overlaps of the swept regions. We have
\begin{align*}
 J_s&=\det(I+s\varphi h)
       \sqrt{1+s^2|(I+s\varphi h)^{-1}\nabla\varphi|^2}\\
 &\leqslant 1+sH\varphi+\frac{1}{2}s^2
  \big[(H^2-|h|^2)\varphi^2+(1+Cs)|\nabla\varphi|^2\big]+Cs^3 .
\end{align*}
In fact, the quadratic term in the expansion of the determinant is the sum of the pairwise products of the principal curvatures times $s^2\varphi^2$. For the other factor we used $\sqrt{1+x}\leqslant1+x/2$ and
\[
 \det(I+s\varphi h)\,\|(I+s\varphi h)^{-1}\|_{\rm op}^2
 \leqslant (1+sB^2)^n(1-sB^2)^{-2}\leqslant 1+Cs .
\]
In particular, $C$ is independent of $\sup|\nabla\varphi|$. Integrating and dividing by $s^2/2$, we obtain \eqref{eq:almost-stability}. For Lipschitz $\varphi$, choose nonnegative smooth functions of compact support in $U$ that converge to $\varphi$ uniformly and in $W^{1,2}$ and are bounded by $2B$. By decreasing $s_0(B)$ if necessary, we may apply the preceding estimates uniformly to these functions. Passing to the limit for each fixed $s\in(0,s_0(B))$ proves the assertion.
\end{proof}

\section{A pointwise curvature estimate}\label{sec:power}

Unless otherwise stated, throughout Sections~\ref{sec:power}--\ref{sec:proof} we assume $2\leqslant n\leqslant4$ and normalize $V=e_{n+1}$. Put $W=V^\top$ and $z=\langle X,V\rangle$. Then $W=\nabla z$.

By the Gauss and Codazzi equations, $\operatorname{Ric}=Hh-h^2$ and $\nabla_i h_{jk}=\nabla_j h_{ik}$. Differentiating $z=\langle X,V\rangle$ and $H=\langle V,\nu\rangle$, we have
\begin{align}
 \nabla^2 z&=Hh, & \nabla H&=-h(W,\cdot),&
 \operatorname{Ric}-\nabla^2 z&=-h^2, \label{eq:basic}\\
 (\Delta+\nabla_W)h&=-|h|^2h,&
 \nabla_W h&=-\nabla^2H-Hh^2 . \label{eq:simons}
\end{align}
The second identity in \eqref{eq:simons} follows by differentiating $\nabla H=-h(W,\cdot)$ and using the Codazzi equation. The first then follows from Simons' formula $\Delta h=\nabla^2H+Hh^2-|h|^2h$.

We use $\partial_t^\perp$ for differentiation in the normal parametrization of $M_t=M+tV$. For a scalar invariant under translation with the soliton, $\partial_t^\perp$ acts as $-\nabla_W$ (see Haslhofer \cite[p.~2403, (35)--(37)]{Haslhofer}). In fixed coordinates on the parameter domain we have \cite{Huisken}
\[
 \partial_t g_{ij}=-2Hh_{ij},\quad
 \partial_t h_{ij}=\Delta h_{ij}+|h|^2h_{ij}-2H(h^2)_{ij}.
\]
We take tensor time derivatives in orthonormal frames transported by $\partial_t e_i=Hh_i{}^j e_j$ on the parameter domain. This preserves orthonormality, and the two frame derivatives in $\partial_t(h(e_i,e_j))$ cancel the last term above. Thus,
\begin{equation}
 (\partial_t^\perp-\Delta)h=|h|^2h,\quad
 (\partial_t^\perp-\Delta)H=|h|^2H, \quad
 \partial_t^\perp d\mu_t=-H^2d\mu_t.
 \label{eq:evolution}
\end{equation}
Here the area measure is differentiated on the fixed parameter domain.

Taking the trace in \eqref{eq:simons}, we have
\begin{equation}\label{eq:jacobi}
 (\Delta+\nabla_W)H+|h|^2H=0 .
\end{equation}

We shall use the following refined Kato inequality.

\begin{lem}\label{lem:kato}
Let $M^n\subset\R^{n+1}$ be a smooth hypersurface with $n\geqslant2$, and let $T$ denote the trace-free part of $\nabla h$. At every point where $|h|>0$, we have
\begin{equation}\label{eq:kato-trace-free}
 \bigl|\nabla |h|\bigr|
 \leqslant\sqrt{\frac{n}{n+2}}\,|T|
 +\frac{2+\sqrt n}{n+2}\,|\nabla H|.
\end{equation}
In particular,
\begin{equation}\label{eq:kato}
 \bigl|\nabla |h|\bigr|
 \leqslant\sqrt{\frac{n}{n+2}}\,|\nabla h|
 +\sqrt{\frac{3}{n+2}}\,|\nabla H|.
\end{equation}
\end{lem}

\begin{proof}
By the Codazzi equation, $\nabla h$ is fully symmetric with trace $\nabla H$. We may therefore use the estimates in the proof of Proposition~2.1 of Cui, Xu and Yi \cite{CuiXuYi}. Substituting their (2.11) and (2.12) into (2.8) gives \eqref{eq:kato-trace-free}, while their (2.7) gives $|T|\leqslant|\nabla h|$. Since $3(n+2)-(2+\sqrt n)^2=2(\sqrt n-1)^2\geqslant0$, we obtain \eqref{eq:kato}.
\end{proof}

We next record a local graph construction and a lower bound for the curvature integral. Both hold for immersed hypersurfaces in any dimension.

\begin{lem}\label{lem:localgraph}
Let $X\colon M^n\to\R^{n+1}$ be a complete smooth oriented immersed hypersurface and let $p\in M$. Write $B_r^M=B_r^M(p)$ and $D(r)=\{y\in T_pM:|y|<r\}$. Suppose that $|h|\leqslant4$ on $B_1^M$. Then, for $\rho_0=1/64$, there is a diffeomorphism $F$ from $D(\rho_0)$ onto a neighborhood of $p$ in $B_1^M$ such that
\[
 F(0)=p,\quad X(F(y))=X(p)+y+w(y)\nu(p),
\]
where $w$ is smooth and
\[
 \|dF\|\leqslant\frac{4}{\sqrt{15}},\quad |Dw|\leqslant\frac{1}{\sqrt{15}},
 \quad \|w\|_{C^{1,1}(D(\rho_0))}\leqslant C.
\]
If, in addition,
\[
 |h|(p)\geqslant\frac{1}{2},\quad
 \sup_{B_1^M}(|H|+|\nabla H|)\leqslant1,
\]
then
\begin{equation}\label{eq:central-mass}
 \int_{B_1^M}|h|^4\,d\mu\geqslant c.
\end{equation}
The constants $c>0$ and $C$ depend only on $n$.
\end{lem}

\begin{proof}
\smallskip
\noindent\textbf{Step 1. Uniform local graph coordinates.}
Set $r_0=1/16$. For $q\in B_{r_0}^M$, let $\gamma\colon[0,\ell]\to M$ be a unit-speed minimizing geodesic from $p$ to $q$. Then $d_M(p,\gamma(s))=s\leqslant\ell=d_M(p,q)<r_0$, so $|h|\leqslant4$ along $\gamma$. By the Weingarten formula,
\[
 \left|\frac{d}{ds}\nu(\gamma(s))\right|
 =|\overline\nabla_{\dot\gamma}\nu|
 =|h(\dot\gamma)|
 \leqslant |h|\,|\dot\gamma|\leqslant4.
\]
Integrating along $\gamma$, we obtain
\[
 |\nu(q)-\nu(p)|
\leqslant\int_0^\ell\left|\frac{d}{ds}\nu(\gamma(s))\right|\,ds
\leqslant4\ell=4d_M(p,q)<\frac{1}{4}.
\]

Consider the centered projection
\[
 P(q)=\operatorname{proj}_{T_pM}\bigl(X(q)-X(p)\bigr).
\]
Since the orthogonal projection onto $T_pM$ is a fixed linear map, for $v\in T_qM$ we have
\[
 (dP)_qv=dX_q(v)-\langle dX_q(v),\nu(p)\rangle\nu(p).
\]
Using $|dX_q(v)|=|v|$, $\langle dX_q(v),\nu(q)\rangle=0$ and the preceding estimate on the unit normal, we obtain
\[
 |(dP)_qv|^2=|v|^2-\bigl|\langle dX_q(v),\nu(p)-\nu(q)\rangle\bigr|^2\geqslant\frac{15}{16}|v|^2.
\]
In particular, $(dP)_q\colon T_qM\to T_pM$ is invertible and
\[
 \bigl\|(dP)_q^{-1}\bigr\|\leqslant\frac{4}{\sqrt{15}}.
\]

For $y\in D(\rho_0)$, we lift the radial segment $t\mapsto ty$ by solving
\[
 \dot q_y(t)=(dP)_{q_y(t)}^{-1}y,\quad q_y(0)=p.
\]
Since $(dP)_q$ is invertible throughout $B_{r_0}^M$, the vector field $q\mapsto(dP)_q^{-1}y$ is smooth and depends smoothly on $y$. The bound $|\dot q_y(t)|\leqslant 2|y|$ implies that
\[
 d_M(p,q_y(t))\leqslant 2t|y|<2\rho_0<r_0
\]
for $0\leqslant t\leqslant 1$ as long as the solution exists. By completeness, $\overline B_{2\rho_0}^M$ is a compact subset of $B_{r_0}^M$. The continuation theorem for ordinary differential equations therefore ensures that the solution extends past $t=1$.

Since $\frac{d}{dt}P(q_y(t))=y$ and $P(p)=0$, we obtain $P(q_y(t))=ty$. By smooth dependence on $y$, the endpoint map $F(y)=q_y(1)$ is smooth. We have $F(0)=p$ and $P\circ F=\mathrm{id}_{D(\rho_0)}$. Differentiating the latter identity, we obtain
\[
 (dF)_y=(dP)_{F(y)}^{-1},\quad
 \|(dF)_y\|\leqslant\frac{4}{\sqrt{15}}.
\]
Thus $F$ is a diffeomorphism onto its image, with inverse $P$ restricted to this image.

Finally, since $P(F(y))=y$, we decompose $X(F(y))-X(p)$ with respect to
\[
 \R^{n+1}=T_pM\oplus\operatorname{span}\{\nu(p)\}
\]
and obtain
\[
 X(F(y))=X(p)+y+w(y)\nu(p),\quad y\in D(\rho_0),
\]
where
\[
 w(y)=\langle X(F(y))-X(p),\nu(p)\rangle.
\]
In particular, $w$ is smooth and $w(0)=0$.

Set $\omega=\sqrt{1+|Dw|^2}$ and $\widehat H=H\circ F$.
Since $X(p)$ and $\nu(p)$ are fixed vectors, we differentiate with respect to $y$ to obtain, for any $\xi,\zeta\in T_pM$,
\[
 \begin{aligned}
 d(X\circ F)_y(\xi)
 &=\xi+(Dw\cdot\xi)\nu(p),\\
 D^2(X\circ F)_y(\xi,\zeta)
 &=D^2w(\xi,\zeta)\nu(p).
 \end{aligned}
\]
The vector $\nu(p)-Dw$ is orthogonal to every tangent vector $d(X\circ F)_y(\xi)$ and has length $\omega$. The estimate $|\nu(F(y))-\nu(p)|<1/4$ implies that $\langle\nu(F(y)),\nu(p)\rangle>0$. Thus we obtain the unit normal
\[
 \nu\circ F=\frac{\nu(p)-Dw}{\omega}.
\]
From the definitions of the induced metric and the second fundamental form, we obtain
\[
 |dF(\xi)|^2=|\xi|^2+|Dw\cdot\xi|^2,\quad
 F^*h=\frac{D^2w}{\omega}.
\]
Combining the identity for the induced metric with the estimate $\|dF\|\leqslant4/\sqrt{15}$, we find
\[
 |Dw\cdot\xi|^2
 =|dF(\xi)|^2-|\xi|^2
 \leqslant\frac{1}{15}|\xi|^2.
\]
Thus $|Dw|\leqslant1/\sqrt{15}$ and $\omega\leqslant4/\sqrt{15}$. Furthermore, using $|h|\leqslant4$, we obtain
\[
 \begin{aligned}
 |D^2w(\xi,\zeta)|
 &=\omega|h(dF(\xi),dF(\zeta))|\\
 &\leqslant \omega|h|\,|dF(\xi)|\,|dF(\zeta)|\\
 &\leqslant C|\xi|\,|\zeta|.
 \end{aligned}
\]
Combining these bounds with $w(0)=0$, we obtain a uniform $C^{1,1}$ estimate for $w$. This proves the first assertion.

\smallskip
\noindent\textbf{Step 2. A positive lower bound for the curvature integral.}
Assume now that $|h|(p)\geqslant1/2$ and $\sup_{B_1^M}(|H|+|\nabla H|)\leqslant1$. By the chain rule and the bound for $dF$, we have $\|\widehat H\|_{C^{0,1}(D(\rho_0))}\leqslant C$.

Taking the trace of $F^*h$ with respect to the induced metric $F^*g$, we obtain in orthonormal coordinates on $T_pM$
\[
 a^{ab}\partial_{ab}w=\omega\widehat H,\quad
 a^{ab}=g^{ab}=\delta_{ab}-\frac{\partial_a w\,\partial_b w}{\omega^2}.
\]
Since $\omega\leqslant4/\sqrt{15}$, for every $\xi\in\R^n$ we have
\[
 \frac{15}{16}|\xi|^2
 \leqslant\frac{|\xi|^2}{\omega^2}
 \leqslant a^{ab}\xi_a\xi_b
 \leqslant|\xi|^2.
\]

The uniform $C^{1,1}$ bound for $w$ implies that both $a^{ab}$ and $\omega$ are uniformly Lipschitz. Since $\|\widehat H\|_{C^{0,1}}\leqslant C$, the right-hand side $\omega\widehat H$ is also uniformly Lipschitz. Fix $\alpha=1/2$. Applying the interior Schauder estimates \cite{GT}, we obtain
\[
 \|w\|_{C^{2,\alpha}(D(\rho_0/2))}\leqslant C\left(\|w\|_{C^0(D(\rho_0))}+\|\omega\widehat H\|_{C^{0,\alpha}(D(\rho_0))}\right)\leqslant C,
\]
where $C$ depends only on $n$. In particular,
\[
 Q=|h|^2\circ F
 =\frac{a^{ac}a^{bd}\,\partial_{ab}w\,\partial_{cd}w}{\omega^2}
\]
has a uniform H\"older modulus there. Since $Q(0)=|h|^2(p)\geqslant1/4$, we can choose $\delta\in(0,\rho_0/2)$ depending only on $n$ such that $Q\geqslant1/8$ on $D(\delta)$. Using $F(D(\delta))\subset B_1^M$ and the area element $\omega\,dy$ with $\omega\geqslant1$, we obtain
\[
 \int_{B_1^M}|h|^4\,d\mu
 \geqslant\int_{D(\delta)}Q^2\omega\,dy
 \geqslant\frac{\omega_n\delta^n}{64}=:c>0,
\]
where $\omega_n$ is the volume of the Euclidean unit $n$-ball.
\end{proof}

We now return to entire translating graphs in dimensions $2\leqslant n\leqslant4$. The following estimate is independent of the translation speed.
\begin{lem}\label{lem:flat}
There exist constants $D_*>1$ and $\delta_*>0$, depending only on $n$, with the following property. Let $M$ be an entire translating graph of arbitrary positive speed. If, for some $p\in M$,
\begin{equation}\label{eq:flat}
 |h|\leqslant4,\quad H+|\nabla H|\leqslant\delta_* \quad\text{on }B^M_{D_*}(p),
\end{equation}
then $|h|(p)<1/2$.
\end{lem}

\begin{proof}
Under a translation and dilation $\bar X=\lambda(X-a)$ with $\lambda>0$, the unit normal is unchanged and the mean curvature scales by $\lambda^{-1}$. Thus $\bar H=\lambda^{-1}H=\langle V/\lambda,\bar\nu\rangle$, so the rescaled hypersurface is again an entire translating graph, with velocity $\bar V=V/\lambda$. In particular, $\bar H>0$, and the area bound \eqref{eq:area} and the one-sided estimate \eqref{eq:almost-stability} apply with constants independent of $|\bar V|$.

Suppose the assertion fails. For each integer $j\geqslant2$, take $D_*=j$ and $\delta_*=1/j$ and choose a counterexample with center $p_j$. Thus on $B_j^M(p_j)$ we have
\[
 |h|\leqslant4,\quad
 |h|(p_j)\geqslant1/2,\quad
 H+|\nabla H|\leqslant1/j.
\]
We suppress the index $j$ in the geometric quantities and write $B_r^M$ for the intrinsic ball of radius $r$ centered at $p_j$. By \eqref{eq:area}, we have $|B_r^M|\leqslant Cr^n$.

Applying Lemma~\ref{lem:localgraph} on $B_1^M$, we obtain
\[
 \int_{B_1^M}|h|^4\,d\mu\geqslant c>0
\]
with $c$ independent of $j$. We will contradict this lower bound by estimating the same integral with a logarithmic cutoff.

\smallskip
\noindent\textbf{Step 1. An integral curvature estimate.}
We adapt the $L^4$ estimate of Schoen, Simon and Yau \cite[Theorem~1]{SSY} for stable minimal hypersurfaces, keeping track of the errors from \eqref{eq:almost-stability} and the terms involving $H$ and $\nabla H$.
Fix $R>2$. Throughout this step, $C$ is independent of $j$ and $R$, whereas $o_j(1)$ may depend on $R$ and tends to zero as $j\to\infty$ for fixed $R$. Let $0\leqslant\psi\leqslant1$ be Lipschitz and supported in $\overline B_R^M$, with $|\nabla\psi|\leqslant4$. For all sufficiently large $j$, we have $j>2R$ and $s_j=j^{-1/2}<s_0(4)$. Applying \eqref{eq:almost-stability} on $B_{2R}^M$ with $\varphi=|h|\psi$ and $s=s_j$, we obtain
\begin{equation}\label{eq:approx-test}
 \int |h|^4\psi^2
 \leqslant (1+Cs_j)\int |\nabla(|h|\psi)|^2+o_j(1).
\end{equation}
The error is bounded by $CR^n(j^{-2}+\frac{j^{-1}}{s_j}+s_j)$. We retain the factor $1+Cs_j$ until the gradient integral has been estimated.

Since $n\leqslant4$, the refined Kato inequality \eqref{eq:kato} in Lemma~\ref{lem:kato} and Young's inequality imply
\[
 \bigl|\nabla |h|\bigr|^2\leqslant\frac{3}{4}|\nabla h|^2+C|\nabla H|^2.
\]

Integrating Simons' identity against $\psi^2h$ and using $\nabla_i h_{ij}=\nabla_j H$, we obtain
\[
 \int |h|^4\psi^2
 =\int\psi^2|\nabla h|^2
  +2\int |h|\psi\langle\nabla |h|,\nabla\psi\rangle+o_j(1).
\]
Indeed, the error term is
\[
 -\int\psi^2|\nabla H|^2-2\int\psi h(\nabla\psi,\nabla H)
 +\int H\psi^2\operatorname{tr}(h^3).
\]
Its absolute value is at most $CR^n(j^{-1}+j^{-2})$ by the bounds on $B_{2R}^M$. By the product rule, we have
\[
 \int|\nabla(|h|\psi)|^2
 =\int\psi^2\bigl|\nabla |h|\bigr|^2
  +2\int |h|\psi\langle\nabla |h|,\nabla\psi\rangle
  +\int |h|^2|\nabla\psi|^2.
\]
In \eqref{eq:approx-test}, the mixed term in the Simons identity cancels the mixed term from the gradient integral with coefficient one. Using the preceding gradient bound, we obtain
\[
 \frac{1}{4}\int\psi^2|\nabla h|^2
 \leqslant \int |h|^2|\nabla\psi|^2
 +Cs_j\int|\nabla(|h|\psi)|^2+o_j(1).
\]
The product rule and the ordinary Kato inequality imply
\[
 \int|\nabla(|h|\psi)|^2
 \leqslant 2\int\psi^2|\nabla h|^2+2\int |h|^2|\nabla\psi|^2.
\]
For all sufficiently large $j$, we absorb the resulting $Cs_j\int\psi^2|\nabla h|^2$ term on the left. Returning to \eqref{eq:approx-test}, we find
\[
 \int |h|^4\psi^2\leqslant C\int |h|^2|\nabla\psi|^2+o_j(1).
\]
For $\psi=\chi^2$, we obtain by the Cauchy--Schwarz inequality
\[
  \int |h|^2|\nabla\psi|^2
  =4\int |h|^2\chi^2|\nabla\chi|^2
 \leqslant4\left(\int |h|^4\chi^4\right)^{1/2}            \left(\int|\nabla\chi|^4\right)^{1/2}.
\]
Applying Young's inequality, we obtain
\[
 \int |h|^4\chi^4\leqslant C\int|\nabla\chi|^4+o_j(1).
\]

\smallskip
\noindent\textbf{Step 2. The logarithmic cutoff.}
Let $R=2^m$ with $m\geqslant2$, and put $r=d_M(p_j,\cdot)$. Choose
\[
 \chi(r)=
 \begin{cases}
  1,&r\leqslant1,\\[2pt]
  \displaystyle\frac{\log(R/r)}{\log R},&1<r<R,\\[4pt]
  0,&r\geqslant R.
 \end{cases}
\]
Then $\chi^2$ is admissible in Step~1. On $1<r<R$, we have $|\nabla\chi|\leqslant\frac{1}{r\log R}$ almost everywhere. Using the volume bound and summing over dyadic annuli, we obtain
\[
 \int|\nabla\chi|^4
 \leqslant\frac{C}{(\log R)^4}\sum_{\ell=0}^{m-1}2^{(n-4)\ell}
 \leqslant\frac{C}{(\log R)^3},
\]
where the last inequality uses $n\leqslant4$. Since $\chi=1$ on $B_1^M$, we obtain from \eqref{eq:central-mass} and Step~1
\[
 c\leqslant\frac{C}{(\log R)^3}+o_j(1).
\]
First let $j\to\infty$ with $R$ fixed, and then let $R\to\infty$. This contradicts $c>0$.
\end{proof}

\begin{lem}\label{lem:localbounds}
For a unit-speed entire translating graph, there is a constant $C$ depending only on $n$ such that
\begin{equation}\label{eq:local}
 |h|\leqslant C,\quad |\nabla H|+|\nabla^2 H|\leqslant CH .
\end{equation}
\end{lem}

\begin{proof}
Let $D_*$ and $\delta_*$ be the constants in Lemma~\ref{lem:flat}. We first show that
\[
 \sup_M |h|\leqslant \max\left\{2D_*,\frac{3}{\delta_*}\right\}.
\]
Suppose otherwise and choose $q\in M$ with $|h|(q)>\max\{2D_*,3/\delta_*\}$. By completeness, the closed intrinsic unit ball about $q$ is compact. Let $p$ maximize $(1-d_M(q,x))|h|(x)$ on this ball. Setting $r=1-d_M(q,p)$ and $\lambda=|h|(p)$, we have
\[
 \lambda\geqslant r\lambda\geqslant |h|(q)>\max\{2D_*,3/\delta_*\}.
\]
If $x\in B^M_{r/2}(p)$, then $1-d_M(q,x)>r/2$ by the triangle inequality. The choice of $p$ therefore gives $|h|(x)\leqslant2\lambda$.

Set $\bar X=\lambda(X-X(p))$ and $\bar M=\bar X(M)$. Since $\lambda r/2>D_*$, the image of $B^M_{r/2}(p)$ contains $B^{\bar M}_{D_*}(0)$. On the latter ball, $|\bar h|\leqslant2$ and $|\bar h|(0)=1$. Since $|V|=1$, we have $0<H\leqslant1$ and $|\nabla H|\leqslant|h|$ by \eqref{eq:basic}. Hence
\[
 \bar H+|\bar\nabla\bar H|
 =\frac{H}{\lambda}+\frac{|\nabla H|}{\lambda^2}
 \leqslant\frac{3}{\lambda}<\delta_*.
\]
Lemma~\ref{lem:flat} applies to the rescaled translator with velocity $V/\lambda$ and gives $|\bar h|(0)<1/2$, a contradiction.

Applying Lemma~\ref{lem:localgraph} after a fixed dilation depending only on $n$ and scaling back, we obtain at every $p\in M$ a graph of uniform size with a uniform $C^{1,1}$ bound. Let $F$ be the graph parametrization with $F(0)=p$, and let $E_1,\ldots,E_n$ be an orthonormal basis of $T_pM$. In the coordinates $y^a=\langle X-X(p),E_a\rangle$, the graph height $w$ satisfies
\[
 a^{ab}\partial_{ab}w=\langle V,\nu(p)-Dw\rangle,
\]
where $(a^{ab})$ is the inverse graph metric. From the $C^{1,1}$ bound, we deduce that the equation is uniformly elliptic and that the coefficients and the right-hand side are uniformly Lipschitz. Applying the interior Schauder estimates \cite{GT}, we obtain a uniform $C^{2,1/2}$ bound for $w$ on a smaller disk. In particular, $q_0=|h|^2\circ F$ has a uniform $C^{0,1/2}$ bound there.

Since $\Delta X=H\nu$ and $H\nu+W=V$, we have
\[
 (\Delta+\nabla_W)y^a=\langle V,E_a\rangle=:V^a.
\]
Thus, by \eqref{eq:jacobi}, the positive function $v=(H\circ F)/H(p)$ satisfies
\[
 a^{ab}\partial_{ab}v+V^a\partial_a v+q_0v=0,\quad v(0)=1.
\]
To apply Harnack's inequality, set $U(y,s)=e^s v(y)$. Since $U_s=U_{ss}=U$, we obtain
\[
 a^{ab}\partial_{ab}U+U_{ss}+V^a\partial_a U+(q_0-1)U_s=0.
\]
This equation is uniformly elliptic with bounded drift and no zeroth-order term. Applying the interior Harnack inequality on a ball of fixed radius centered at $(0,0)$ and using $U(0,0)=1$, we obtain an upper bound for $U$ on the concentric half-ball that is independent of $p$. Restricting to $s=0$ and applying the interior Schauder estimate to the equation for $v$, we obtain $|Dv(0)|+|D^2v(0)|\leqslant C$. Using the uniform bounds for the metric and the Christoffel symbols in these coordinates, we then have
\[
 |\nabla H|(p)+|\nabla^2H|(p)\leqslant C H(p),
\]
as required.
\end{proof}

\begin{prop}\label{prop:power}
There exist constants $0<\gamma<1$ and $C>0$ such that
\begin{equation}\label{eq:power}
 |h|\leqslant CH^\gamma
\end{equation}
on $M$.
\end{prop}

\begin{proof}
Set $f=-\log H$ and define
\[
 S=|\nabla f|^2,\quad Q=S-2\nabla_W f+|h|^2.
\]
We argue by contradiction. After choosing $\gamma$, we assume that $|h|/H^\gamma$ is unbounded and select points where this ratio is large. A differential inequality for $Q$ controls how far $f$ can decrease along suitable paths in the backward flow. This allows us to construct an intrinsic ball on which the rescaled hypersurface satisfies the hypotheses of Lemma~\ref{lem:flat}, while the curvature at its center is close to one.

\smallskip
\noindent\textbf{Step 1. A differential inequality for $Q$.}
Put $\mathcal L=\Delta+\nabla_W$ and $\mathcal D=\mathcal L-2\nabla_{\nabla f}$. By \eqref{eq:basic} and \eqref{eq:jacobi}, we have $\mathcal Lf=S+|h|^2$ and $\mathcal Lz=1$. From the weighted Bochner formula and \eqref{eq:simons}, we obtain
\begin{align*}
 \mathcal DS
 &=2|\nabla^2f|^2+2\langle\nabla f,\nabla(|h|^2)\rangle-2|h(\nabla f,\cdot)|^2,\\
 \mathcal D(|h|^2)
 &=2|\nabla h|^2-2|h|^4-2\langle\nabla f,\nabla(|h|^2)\rangle.
\end{align*}
The terms involving $\nabla(|h|^2)$ cancel when these identities are added.

To compute $\mathcal D(\nabla_W f)$, use $W=\nabla z$ and $\operatorname{Ric}-\nabla^2z=-h^2$. Commuting $\mathcal L$ with the gradient, we obtain
\[
 \mathcal LW=-h^2W,\quad
 \mathcal L\nabla f=\nabla(S+|h|^2)-h^2\nabla f.
\]
In the product rule for $\mathcal D\langle W,\nabla f\rangle$, the term $\nabla_W S$ cancels $2\nabla^2f(W,\nabla f)$. Since $\nabla W=Hh$ and $h(W,\cdot)=H\,df$, we obtain
\[
 \mathcal D(\nabla_W f)
 =\nabla_W(|h|^2)+2H\langle h,\nabla^2f\rangle-4Hh(\nabla f,\nabla f).
\]
Substituting $\nabla_Wh=-\nabla^2H-Hh^2$ and $\nabla^2H=H(df\otimes df-\nabla^2f)$, we obtain
\[
 \mathcal D(\nabla_W f)
 =4H\langle h,\nabla^2f\rangle-6Hh(\nabla f,\nabla f)-2H\operatorname{tr}(h^3).
\]
Combining the three identities, we obtain
\[
\begin{aligned}
 \mathcal DQ
 &=2|\nabla^2f|^2+2|\nabla h|^2-2|h(\nabla f,\cdot)|^2-2|h|^4\\
 &\quad-8H\langle h,\nabla^2f\rangle+12Hh(\nabla f,\nabla f)
 +4H\operatorname{tr}(h^3).
\end{aligned}
\]
By Young's inequality and $H\leqslant\sqrt n\,|h|$, it follows that
\[
 \mathcal DQ\geqslant|\nabla^2 f|^2-C|h|^2S-C|h|^4.
\]
Since $2\Delta f=Q+S+|h|^2$, wherever $Q\geqslant0$ we have
\[
 |\nabla^2f|^2\geqslant\frac{(\Delta f)^2}{n}\geqslant\frac{(Q+S)^2}{4n}.
\]
Hence
\begin{equation}\label{eq:Q}
 \mathcal DQ\geqslant c(Q+S)^2-C|h|^4
 \quad\text{on }\{Q\geqslant0\},\quad c=\frac{1}{8n}.
\end{equation}

\smallskip
\noindent\textbf{Step 2. A uniform bound for the quotient.}
Fix $0<\gamma\leqslant1/40$ and $\varepsilon>0$. Set $U=H^{2\gamma}+\varepsilon$ and $v=Q/U$. We claim that
\begin{equation}\label{eq:quot}
 Q(x)\leqslant C_0 U(x)\sup_M\frac{|h|^2}{U},
\end{equation}
where $C_0$ is independent of $\gamma$ and $\varepsilon$. In particular, we can choose $\gamma$ after obtaining this estimate.

Differentiating directly, we obtain
\[
 \mathcal DU=H^{2\gamma}\bigl[-2\gamma|h|^2+2\gamma(1+2\gamma)S\bigr].
\]
By the quotient rule,
\[
 \bigl(\mathcal D+2\nabla_{\nabla\log U}\bigr)v
 =\frac{1}{U}\bigl(\mathcal DQ-v\mathcal DU\bigr).
\]
Lemma~\ref{lem:localbounds} bounds $|h|$ and $|\nabla f|$, so $v$ is bounded above for fixed $\varepsilon$. The drift in the last identity is uniformly bounded since $|\nabla\log U|\leqslant2\gamma|\nabla f|$.

It suffices to consider $\sup_M v>0$. To apply the maximum principle (cf.~\cite{Omori,Yau}), set $a=(1+|X|^2)^{1/2}$. Since $M$ is proper, $v-\alpha a$ attains a maximum at some $p_\alpha$, and $v(p_\alpha)\to\sup_M v$ as $\alpha\downarrow0$. We have $|\nabla a|\leqslant1$ and
\[
 \Delta a=\frac{n+H\langle X,\nu\rangle}{a}-\frac{|X^\top|^2}{a^3}\leqslant n+1.
\]
Thus $\bigl(\mathcal D+2\nabla_{\nabla\log U}\bigr)v(p_\alpha)\leqslant C\alpha$. For small $\alpha$ we have $Q(p_\alpha)>0$. Applying \eqref{eq:Q} at this point and using $H^{2\gamma}\leqslant U$, we obtain
\[
 c(Q+S)^2\leqslant C|h|^4+2\gamma(1+2\gamma)SQ+C\alpha U.
\]
Since $n\leqslant4$ and $\gamma\leqslant1/40$, we have $\gamma(1+2\gamma)\leqslant c$. The inequality $4SQ\leqslant(Q+S)^2$ therefore allows us to absorb the middle term. Dividing by $U^2$, we obtain
\[
 v(p_\alpha)^2\leqslant C\left(\sup_M\frac{|h|^2}{U}\right)^2
 +\frac{C\alpha}{\varepsilon}.
\]
Letting $\alpha\downarrow0$ with $\varepsilon$ fixed proves \eqref{eq:quot}.

\smallskip
\noindent\textbf{Step 3. Curvature control on a superlevel set of $f$.}
Let $D_*$ be the radius in Lemma~\ref{lem:flat}. Choose the constants successively so that
\[
 C_1=16C_0,\quad C_2>C_1+1,\quad L>2C_2D_*,\quad
 0<\gamma\leqslant\min\left\{\frac{1}{40},\frac{\log 2}{L}\right\}.
\]
The choice of $L$ ensures that the final rescaled ball will have radius greater than $D_*$.

Suppose that $|h|/H^\gamma$ is unbounded. Take $\varepsilon_j\downarrow0$, set $U_j=H^{2\gamma}+\varepsilon_j$, and choose $x_j$ such that
\[
 \frac{|h|(x_j)}{\sqrt{U_j(x_j)}}\geqslant
 \frac{1}{2}\sup_M\frac{|h|}{\sqrt{U_j}}.
\]
The suprema tend to infinity because the functions increase pointwise to $|h|/H^\gamma$. Write $\lambda_j=|h|(x_j)$, $H_j=H(x_j)$ and $f_j=f(x_j)$. Then $\lambda_j/H_j^\gamma\to\infty$. By Lemma~\ref{lem:localbounds}, $\lambda_j$ is bounded, so $H_j\to0$. In particular,
\begin{equation}\label{eq:three-ratios}
 \frac{H_j}{\lambda_j^m}
 =H_j^{1-m\gamma}\left(\frac{H_j^\gamma}{\lambda_j}\right)^m
 \longrightarrow0,\quad m=1,2,3.
\end{equation}
Set $E_j=\{f\geqslant f_j-L\}$. On $E_j$ we have $H\leqslant e^LH_j$ and hence $U_j\leqslant e^{2\gamma L}U_j(x_j)\leqslant4U_j(x_j)$. By the choice of $x_j$ and \eqref{eq:quot}, we now obtain
\begin{equation}\label{eq:region}
 |h|\leqslant4\lambda_j,\quad Q\leqslant C_1\lambda_j^2,\quad
 H\leqslant e^LH_j\quad\text{on }E_j.
\end{equation}

\smallskip
\noindent\textbf{Step 4. Curvature control on an intrinsic ball.}
Let $\Phi_\tau$ be the flow generated by $W$. Since $|W|\leqslant1$, we have $d_M(p,\Phi_\tau(p))\leqslant|\tau|$. The completeness of $M$ therefore ensures that $\Phi_\tau$ exists for all $\tau\in\R$.

In backward time $\tau=-t$, the normal parametrization satisfies
\[
 \begin{aligned}
 X_\tau&=X\circ\Phi_\tau-\tau V,& \partial_\tau X_\tau&=-(H\nu)\circ\Phi_\tau,\\
 g(\tau)&=\Phi_\tau^*g,& \partial_\tau g(\tau)&=2\Phi_\tau^*(Hh).
 \end{aligned}
\]
Write $f_\tau=f\circ\Phi_\tau$ and $T_j=\frac{L}{C_2\lambda_j^2}$. We will show that, for all sufficiently large $j$,
\[
 B^{g(T_j)}_{\lambda_j T_j/2}(x_j)
 \subset\Phi_{T_j}^{-1}(E_j)=\{f_{T_j}\geqslant f_j-L\}.
\]

First consider a piecewise smooth path $\alpha(\tau)$ starting at $x_j$, with tangential velocity $Z=dX_\tau(\dot\alpha)$. In the path calculation below, all geometric quantities on the original graph are evaluated at $\Phi_\tau(\alpha(\tau))$. We identify tangent vectors at this point with their ambient images under $dX$. Along this path, we obtain from the definition of $Q$
\begin{align*}
 2\frac{d}{d\tau}f_\tau(\alpha(\tau))
 &=2\nabla_W f+2\langle\nabla f,Z\rangle\\
 &=|\nabla f+Z|^2+|h|^2-Q-|Z|^2\geqslant-Q-|Z|^2.
\end{align*}
Suppose $|Z|\leqslant\lambda_j$. Up to the first time that $f_\tau(\alpha(\tau))=f_j-L$, estimate \eqref{eq:region} bounds the rate of decrease of $f_\tau(\alpha(\tau))$ by $\frac{C_1+1}{2}\lambda_j^2$. By time $T_j$ the decrease can therefore be at most
\[
 \frac{C_1+1}{2}\lambda_j^2T_j=\frac{C_1+1}{2C_2}L<L.
\]
Thus the path stays in $\Phi_\tau^{-1}(E_j)$ for as long as the speed bound holds and $\tau\leqslant T_j$.

We next relate the speed bound to distance in the final metric $g(T_j)$. Suppose a path satisfying the bound reaches a parameter point $p$ at time $s$. Keep $p$ fixed from $s$ to $T_j$. This continuation has zero tangential speed, so \eqref{eq:region} holds along it. For each fixed $0\ne\xi\in T_pM$, by the metric evolution,
\[
 \left|\frac{d}{d\tau}\log|\xi|_{g(\tau)}\right|
 =\frac{|(\Phi_\tau^*(Hh))_p(\xi,\xi)|}{|\xi|_{g(\tau)}^2}\leqslant (H|h|)(\Phi_\tau(p))
 \leqslant4e^LH_j\lambda_j.
\]
Integrating and using \eqref{eq:three-ratios} with $m=1$, we obtain
\begin{equation}\label{eq:material}
 |\xi|_{g(s)}
 \leqslant\exp\left(\frac{4e^LL}{C_2}\frac{H_j}{\lambda_j}\right)|\xi|_{g(T_j)}
 =(1+o(1))|\xi|_{g(T_j)},
\end{equation}
uniformly in $p$ and $s$ reached in this way. This comparison requires the speed bound only up to time $s$, since we keep the parameter point fixed thereafter.

Since $g(T_j)$ is complete, we can join $x_j$ to any point in the stated ball by a minimizing $g(T_j)$-geodesic $\alpha$ with constant speed at most $\lambda_j/2$ on $[0,T_j]$. Applying \eqref{eq:material} to the constant path at $x_j$, we obtain $|\dot\alpha(0)|_{g(0)}<\lambda_j$ for sufficiently large $j$. If the evolving speed first reached $\lambda_j$ at time $s$, the path up to $s$ would satisfy the speed bound. We could then apply \eqref{eq:material} at $\alpha(s)$ with $\xi=\dot\alpha(s)$ to obtain
\[
 |\dot\alpha(s)|_{g(s)}\leqslant(1+o(1))\frac{\lambda_j}{2}<\lambda_j.
\]
Hence the speed stays below $\lambda_j$ throughout, and the endpoint belongs to $\Phi_{T_j}^{-1}(E_j)$. This proves the inclusion.

\smallskip
\noindent\textbf{Step 5. Rescaling and application of Lemma~\ref{lem:flat}.}
By Steps~3 and~4, the curvature on the entire final ball is bounded by $4\lambda_j$. To control the curvature at its center, follow the parameter point $x_j$ from time zero to $T_j$. Its tangential speed is zero, so \eqref{eq:region} holds along this trajectory. By \eqref{eq:local} and \eqref{eq:simons},
\[
 \bigl|\partial_\tau^\perp |h|\bigr|=\bigl|\nabla_W |h|\bigr|
 \leqslant|\nabla_W h|\leqslant CH\leqslant Ce^LH_j.
\]
The change in the central curvature, divided by its initial value $\lambda_j$, is at most
\[
 \frac{Ce^LH_jT_j}{\lambda_j}
 =\frac{Ce^LL}{C_2}\frac{H_j}{\lambda_j^3}\longrightarrow0
\]
by \eqref{eq:three-ratios} with $m=3$.

Dilate the final slice about its center by $\lambda_j$. The intrinsic radius becomes $\frac{\lambda_j^2T_j}{2}=\frac{L}{2C_2}>D_*$. On the concentric ball of radius $D_*$, we have $|\bar h|\leqslant4$ and $|\bar h|(0)\to1$. Finally, $|\nabla H|\leqslant CH$ by Lemma~\ref{lem:localbounds}, so on the same ball
\[
 |\bar H|\leqslant\frac{e^LH_j}{\lambda_j},\quad
 |\bar\nabla\bar H|\leqslant\frac{Ce^LH_j}{\lambda_j^2}.
\]
Both bounds tend to zero by \eqref{eq:three-ratios} with $m=1,2$. Thus \eqref{eq:flat} holds for sufficiently large $j$, and Lemma~\ref{lem:flat} implies $|\bar h|(0)<1/2$, contradicting $|\bar h|(0)\to1$. We conclude that $|h|/H^\gamma$ is bounded, proving \eqref{eq:power}.
\end{proof}

\section{An integral inequality}\label{sec:ratio}

To estimate $|h|/H$, we test the Jacobi equation \eqref{eq:jacobi} for $H$ with $\eta^2w/H$, where $\eta$ is a space-time cutoff and $w$ is a weight positive precisely on $\{|h|>KH\}$. The drift term then involves $w\,\partial_t^\perp\log H$. To integrate this term by parts in time, we introduce a nonpositive function $G(\rho,s)$ satisfying $G_s(|h|,H)=w/H$. Its sign controls the terminal term, and the bound $H/|h|<1/K$ on $\{w>0\}$ controls the remaining drift terms.

For a finite interval $[t_0,t_1]$, put
\[
 \mathcal M=\{(X,t):t_0\leqslant t\leqslant t_1,\ X\in M_t\}.
\]
In what follows, we integrate over $\mathcal M$ and its subsets with respect to $d\mu_t\,dt$ and over each time slice with respect to $d\mu_t$.

$D$ denotes the Euclidean spatial derivative and $\partial_t^{\rm amb}$ the time derivative at a fixed ambient point. If $\eta$ is an ambient function restricted to the normally parametrized flow, then
\begin{equation}\label{eq:cutoff-speed}
 \partial_t^\perp\eta=\partial_t^{\rm amb}\eta+H\langle D\eta,\nu\rangle .
\end{equation}

Write $P=h/|h|$ for the normalized second fundamental form and set $\theta=KH/|h|$. Our aim is to show that $\{\theta<1\}=\{|h|>KH\}$ is empty for sufficiently large $K$. To localize the integrals to this region, define
\[
 F=|h|(1-\theta)_+^{10},\quad p=\frac{61}{20},\quad w=F^p .
\]
We choose $p$ so that $p>3$ and $p-1+0.3>p^2/4$. The first inequality ensures decay in Section~\ref{sec:proof}, and the second allows us to absorb the gradient term in Proposition~\ref{prop:integral}.

The weight $w$ is positive precisely where $\theta<1$.
We take logarithmic derivatives of $F$ only on $\{F>0\}$. By definition,
\[
 w=|h|^p(1-\theta)_+^{10p},\quad
 \sqrt w=|h|^{p/2}(1-\theta)_+^{5p}.
\]
For any $\alpha>2$, the function $s\mapsto s_+^\alpha$ is $C^2$ and vanishes at $s=0$ together with its first two derivatives. Since both $10p$ and $5p$ exceed $2$, $w$ and $\sqrt w$ are $C^2$ across $\theta=1$, and both functions and their first and second derivatives vanish there. The terms $w\nabla\log F$ and $w|\nabla\log F|^2$ extend continuously by zero.

\begin{lem}\label{lem:gradient}
For all sufficiently large $K$, we have on $\{F>0\}$
\begin{equation}\label{eq:w-evol}
 (\partial_t^\perp-\Delta)w
 \leqslant p|h|^2w-p(p-1+0.3)w|\nabla\log F|^2.
\end{equation}
\end{lem}

\begin{proof}
By \eqref{eq:evolution} and $|P|=1$,
\begin{align*}
 (\partial_t^\perp-\Delta)|h|&=|h|^3-|h|\,|\nabla P|^2,\\
 (\partial_t^\perp-\Delta)\theta
 &=\theta|\nabla P|^2+2\langle\nabla\log |h|,\nabla\theta\rangle .
\end{align*}
Indeed, the first identity follows by writing $h=|h|P$, and the second by applying the product rule to $|h|\theta=KH$. Applying the product rule to $F=|h|(1-\theta)^{10}$ on $\{\theta<1\}$, we see that the terms containing $\langle\nabla |h|,\nabla\theta\rangle$ cancel. It follows that $(\partial_t^\perp-\Delta)F=|h|^2F-F\mathcal E$, where
\[
 \mathcal E=
 \left(1+\frac{10\theta}{1-\theta}\right)|\nabla P|^2
 +\frac{90|\nabla\theta|^2}{(1-\theta)^2}.
\]

Put $Y=\nabla\log |h|$. Since
\[
 |\nabla h|^2=\bigl|\nabla |h|\bigr|^2+|h|^2|\nabla P|^2,\quad
 \frac{\nabla H}{|h|}=K^{-1}(\nabla\theta+\theta Y),
\]
the refined Kato inequality \eqref{eq:kato} and $n/(n+2)\leqslant2/3$ imply
\[
 |Y|\leqslant\sqrt{\frac{2}{3}}\bigl(|Y|^2+|\nabla P|^2\bigr)^{1/2}
 +\frac{1}{K}(|Y|+|\nabla\theta|).
\]
Squaring and using $(a+b)^2\leqslant(1+K^{-1})a^2+(1+K)b^2$ for $K\geqslant1$, we obtain
\[
 |Y|^2\leqslant\left(\frac{2}{3}+\frac{C}{K}\right)
 (|Y|^2+|\nabla P|^2)+\frac{C}{K}|\nabla\theta|^2.
\]
Rearranging, we find
\[
 |\nabla P|^2\geqslant\left(\frac{1}{2}-\frac{C}{K}\right)|Y|^2
 -\frac{C}{K}|\nabla\theta|^2,
\]
where $C$ is independent of $K$.
To combine the two gradient terms, write
\[
 Z=-\frac{10\nabla\theta}{1-\theta},\quad \nabla\log F=Y+Z .
\]
Since $|\nabla\theta|\leqslant|Z|/10$ and $\frac{90|\nabla\theta|^2}{(1-\theta)^2}=0.9|Z|^2$, for all sufficiently large $K$ we obtain
\begin{align*}
 \mathcal E&\geqslant|\nabla P|^2+0.9|Z|^2\\
 &\geqslant0.48|Y|^2+0.8|Z|^2
 \geqslant0.3|\nabla\log F|^2.
\end{align*}
The last inequality follows from the weighted Cauchy--Schwarz inequality with $0.48\cdot0.8/(0.48+0.8)=0.3$.
Applying the chain rule to $w=F^p$, we obtain \eqref{eq:w-evol}.
\end{proof}

For $\rho,s>0$, define
\[
 G(\rho,s)=
 \begin{cases}
 -\displaystyle\rho^p\int_{Ks/\rho}^1\frac{(1-y)^{10p}}{y}\,dy,
       & Ks<\rho,\\[6pt]
 0,    & Ks\geqslant\rho .
 \end{cases}
\]
We evaluate $G$ and its partial derivatives $G_\rho$ and $G_s$ at $(\rho,s)=(|h|,H)$.

\begin{lem}\label{lem:drift}
Let $\eta\geqslant0$ be smooth on $\R^{n+1}\times[t_0,t_1]$, vanish at $t=t_0$ and have support in $B_{R_0}\times[t_0,t_1]$ for some $R_0<\infty$. Put
\begin{gather*}
 I=\int_{\mathcal M}\eta^2|h|^2w,\quad
 Y_0=\int_{\mathcal M}\eta^2w|\nabla\log F|^2,\\
 E=\int_{\mathcal M}\bigl[w|D\eta|^2+(w+|G|)|\partial_t^{\rm amb}(\eta^2)|\bigr].
\end{gather*}
For every $\varepsilon>0$ and all sufficiently large $K$, we have
\begin{equation}\label{eq:drift}
 I\leqslant\left(\frac{p^2}{4}+\varepsilon\right)Y_0+C_\varepsilon E .
\end{equation}
\end{lem}

\begin{proof}
\textbf{Step 1. Reduction to the drift term.}
Since the graph is proper and moves by translation, all integrations by parts below take place on a compact part of the flow. Put $B_0=\int_{\mathcal M}\eta^2w|\nabla\log H|^2$. By \eqref{eq:jacobi},
\[
 |h|^2=-\Delta\log H-|\nabla\log H|^2-\nabla_W\log H .
\]
Spruck and Xiao \cite[proof of Proposition~2.2(i)]{SpruckXiao} use this identity to prove stability with respect to the weighted measure $e^z\,d\mu$. Here we integrate against $d\mu_t\,dt$ and keep the term involving $\partial_t^\perp\log H$.
Multiplying by $\eta^2w$ and integrating by parts in space, we obtain, for every $\xi>0$,
\begin{equation}\label{eq:complete-square}
 I\leqslant (1+\xi)\int_{\mathcal M}|\nabla(\eta\sqrt w)|^2
          -\frac{\xi}{1+\xi}B_0
          +\int_{\mathcal M}\eta^2 w\,\partial_t^\perp\log H.
\end{equation}
Indeed, with $a=\eta\sqrt w$ and $b=\nabla\log H$, the spatial terms satisfy
\[
 2a\langle\nabla a,b\rangle-a^2|b|^2
 \leqslant(1+\xi)|\nabla a|^2-\frac{\xi}{1+\xi}a^2|b|^2.
\]
In the last term of \eqref{eq:complete-square}, we used $\partial_t^\perp\log H=-\nabla_W\log H$.

The main difficulty is to estimate this term. In the next two steps, we shall prove that
\[
 \int_{\mathcal M}\eta^2w\,\partial_t^\perp\log H
 \leqslant\frac{C}{K}(I+B_0+Y_0)+CE,
\]
where $C$ is independent of $K$. The negative term involving $B_0$ in \eqref{eq:complete-square} will allow us to absorb the corresponding error for sufficiently large $K$.

\smallskip
\noindent\textbf{Step 2. Integration by parts in time.}
The function $G$ is nonpositive. We claim that, at $(\rho,s)=(|h|,H)$,
\begin{equation}\label{eq:G-properties}
 HG_s=w,\quad |h|G_\rho=pG-w,\quad
 |G|\leqslant w|\log\theta|,\quad H|G_\rho|\leqslant\frac{3w}{K}.
\end{equation}
To compute the partial derivatives, first regard $\rho$ and $s$ as independent variables and write $\theta=Ks/\rho$. For $0<\theta<1$, differentiating the integral with respect to its lower limit and applying the chain rule, we obtain
\[
 G_s=\rho^p\frac{(1-\theta)^{10p}}{\theta}\frac{K}{\rho}
 =\frac{\rho^p(1-\theta)^{10p}}{s}.
\]
Moreover, $G(\lambda\rho,\lambda s)=\lambda^pG(\rho,s)$ for every $\lambda>0$. Differentiating this identity at $\lambda=1$, we obtain Euler's identity
\[
 \rho G_\rho+sG_s=pG.
\]
Setting $(\rho,s)=(|h|,H)$ and using $w=|h|^p(1-\theta)^{10p}$, we obtain the first two identities in \eqref{eq:G-properties}.

Since $(1-y)^{10p}\leqslant(1-\theta)^{10p}$ for $\theta\leqslant y\leqslant1$, we have
\[
 |G|\leqslant w|\log\theta|.
\]
Since $0<\theta<1$, we have
\[
 \theta|\log\theta|=-\theta\log\theta\leqslant\frac{1}{e}.
\]
Together with $\frac{H}{|h|}=\frac{\theta}{K}$, this implies that
\begin{equation}\label{eq:HG}
 H|G|\leqslant\frac{|h|w}{eK},
\end{equation}
and hence
\[
 H|G_\rho|=\frac{H}{|h|}(p|G|+w)
 \leqslant\frac{w}{K}\left(1+\frac{p}{e}\right)
 \leqslant\frac{3w}{K}.
\]
As $\theta\to1^-$, the defining integral is $O((1-\theta)^{10p+1})$ and its first two derivatives with respect to $\theta$ tend to zero. Thus $G$ extends by zero as a $C^2$ function across $\theta=1$, and both \eqref{eq:G-properties} and \eqref{eq:HG} hold for $\theta\geqslant1$.
By the chain rule,
\[
 \eta^2w\,\partial_t^\perp\log H
 =\eta^2\partial_t^\perp G-\eta^2G_\rho\partial_t^\perp |h| .
\]
By \eqref{eq:evolution} and \eqref{eq:cutoff-speed} we have
\begin{align*}
 \int_{\mathcal M}\eta^2\partial_t^\perp G
 &=\left[\int_{M_t}\eta^2G\,d\mu_t\right]_{t_0}^{t_1}
   +\int_{\mathcal M}\eta^2H^2G\\
 &\quad-\int_{\mathcal M} G\partial_t^{\rm amb}(\eta^2)
   -2\int_{\mathcal M} \eta GH\langle D\eta,\nu\rangle .
\end{align*}
Since $\eta$ vanishes at $t_0$ and $G\leqslant0$, the first two terms on the right are nonpositive. The third is bounded above by $E$. By \eqref{eq:HG} and Young's inequality, the last term is at most $K^{-1}(I+\int_{\mathcal M}w|D\eta|^2)$.

Combining these bounds with the chain rule, we obtain
\[
 \int_{\mathcal M}\eta^2w\,\partial_t^\perp\log H
 \leqslant-\int_{\mathcal M}\eta^2G_\rho\,\partial_t^\perp|h|+\frac{C}{K}I+CE.
\]

\smallskip
\noindent\textbf{Step 3. Estimate of the curvature term.}
To estimate the term involving $G_\rho$, recall that in the normal parametrization of $M_t=M+tV$, we have $\partial_t^\perp |h|=-\nabla_W |h|$. Using \eqref{eq:simons} and $P=h/|h|$, we obtain
\[
 \begin{aligned}
 \partial_t^\perp |h|
 &=-\frac{1}{|h|}\langle h,\nabla_W h\rangle\\
 &=\frac{1}{|h|}\langle h,\nabla^2 H+Hh^2\rangle\\
 &=\langle P,\nabla^2 H\rangle+\frac{H\,\operatorname{tr}(h^3)}{|h|}.
 \end{aligned}
\]
Since $|\operatorname{tr}(h^3)|\leqslant|h|^3$, the cubic term contributes at most $3I/K$ by \eqref{eq:G-properties}. For the Hessian term, we integrate by parts to obtain
\begin{equation}\label{eq:G-hess-ibp}
 -\int_{\mathcal M}\eta^2G_\rho P_{ij}\nabla_i\nabla_j H
 =\int_{\mathcal M} \nabla_i(\eta^2 G_\rho P_{ij})\,\nabla_j H .
\end{equation}
To estimate the right-hand side, we work on $\{\theta<1\}$. Differentiating $F=|h|(1-\theta)^{10}$ and using
\[
 \nabla\theta=\theta(\nabla\log H-\nabla\log|h|),
\]
we obtain
\[
 \nabla\log|h|
 =\frac{1-\theta}{1+9\theta}\nabla\log F
 +\frac{10\theta}{1+9\theta}\nabla\log H.
\]
Since the coefficients are nonnegative and sum to one, we have
\[
 \bigl|\nabla\log|h|\bigr|\leqslant|\nabla\log F|+|\nabla\log H|.
\]
Differentiating $|h|G_\rho=pG-w$ and using $HG_s=w$ and $\nabla w=pw\nabla\log F$, we obtain
\[
 H\nabla G_\rho
 =(p-1)HG_\rho\nabla\log|h|+p\frac{Hw}{|h|}(\nabla\log H-\nabla\log F).
\]
Since $H/|h|\leqslant1/K$ and $H|G_\rho|\leqslant3w/K$ by \eqref{eq:G-properties}, we obtain
\[
 H|\nabla G_\rho|\leqslant\frac{Cw}{K}(|\nabla\log F|+|\nabla\log H|).
\]
By the contracted Codazzi identity,
\[
 \di P=\frac{H}{|h|}\nabla\log H-P(\nabla\log|h|).
\]
Since $|P|=1$, the bound for $\nabla\log|h|$ implies
\[
 |\di P|\leqslant C\bigl(|\nabla\log F|+|\nabla\log H|\bigr).
\]
Using the product rule and $H|G_\rho|\leqslant3w/K$, we conclude that
\[
 H|\di(G_\rho P)|\leqslant\frac{Cw}{K}
 \bigl(|\nabla\log H|+|\nabla\log F|\bigr).
\]
Both $G_\rho$ and its first derivatives vanish on $\{\theta\geqslant1\}$. Thus the estimate extends by zero to the entire flow, and no boundary term arises at $\theta=1$. Since $|\nabla H|=H|\nabla\log H|$ and $|\nabla\eta|\leqslant|D\eta|$, we expand the derivative in \eqref{eq:G-hess-ibp} and apply Young's inequality to obtain
\[
 \left|\int_{\mathcal M}\nabla_i(\eta^2G_\rho P_{ij})\,\nabla_jH\right|
 \leqslant\frac{C}{K}(B_0+Y_0+E).
\]
Combining this estimate with the bound for the cubic term and the conclusion of Step 2, we obtain
\[
 \int_{\mathcal M}\eta^2w\,\partial_t^\perp\log H
 \leqslant r(I+B_0+Y_0)+CE,\quad r=\frac{C}{K},
\]
where $C$ is independent of $K$.

\smallskip
\noindent\textbf{Step 4. Absorption of the error terms.}
Applying Young's inequality with the same $\xi>0$ as in Step 1, we obtain
\[
 \int_{\mathcal M}|\nabla(\eta\sqrt w)|^2
 \leqslant (1+\xi)\frac{p^2}{4}Y_0+C_\xi E.
\]
Combining this estimate with \eqref{eq:complete-square} and the conclusion of Step 3, we obtain
\[
 (1-r)I
 \leqslant \left((1+\xi)^2\frac{p^2}{4}+r\right)Y_0
-\left(\frac{\xi}{1+\xi}-r\right)B_0+C_\xi E.
\]
First choose $\xi>0$ sufficiently small that $(1+\xi)^2p^2/4<p^2/4+\varepsilon/2$.
Then take $K$ so large that $r<\frac{\xi}{1+\xi}$ and, after division by $1-r$, the coefficient of $Y_0$ is at most $p^2/4+\varepsilon$. This proves \eqref{eq:drift}.
\end{proof}

\begin{prop}\label{prop:integral}
There exist $K,C>0$, independent of $\eta$ and $[t_0,t_1]$, such that
\begin{equation}\label{eq:integral}
 \int_{\mathcal M}\eta^2 |h|^2w
 \leqslant C\int_{\mathcal M}\big[w|D\eta|^2+(w+|G|)|\partial_t^{\rm amb}(\eta^2)|\big]
\end{equation}
for every cutoff $\eta$ as in Lemma \ref{lem:drift}.
\end{prop}

\begin{proof}
Integrate \eqref{eq:w-evol} against $\eta^2$, using its continuous extension across $\theta=1$. Since $\partial_t^\perp d\mu_t=-H^2d\mu_t$ and $\eta$ vanishes at $t_0$, we have
\begin{align*}
 \int_{\mathcal M}\eta^2(\partial_t^\perp-\Delta)w
 &=\int_{M_{t_1}}\eta^2w\,d\mu_{t_1}+\int_{\mathcal M}\eta^2H^2w\\
 &\quad-\int_{\mathcal M}w\,\partial_t^\perp(\eta^2)
          +2\int_{\mathcal M}\eta\langle\nabla\eta,\nabla w\rangle .
\end{align*}
The first two terms are nonnegative. By \eqref{eq:cutoff-speed} and $H\leqslant\sqrt n\,|h|$, the absolute value of the third term is at most $\delta I+C_\delta E$. Since $\nabla w=pw\nabla\log F$, the last term is bounded in absolute value by $\delta Y_0+C_\delta E$. Thus for every $\delta>0$,
\[
 [p(p-1+0.3)-\delta]Y_0\leqslant(p+\delta)I+C_\delta E.
\]
Since $p=61/20$, we have
$p-1+0.3-p^2/4=39/1600>0$.
We may therefore choose $\varepsilon,\delta>0$ sufficiently small so that
\[
 p(p-1+0.3)-\delta>(p+2\delta)\left(\frac{p^2}{4}+\varepsilon\right).
 \]
Taking $K$ sufficiently large in Lemma~\ref{lem:drift} and adding $(p+2\delta)$ times \eqref{eq:drift} to the preceding evolution inequality, we obtain $\delta I\leqslant CE$.
This proves the proposition.
\end{proof}

\section{Proof of the main theorem}\label{sec:proof}

Let $b(s)=\exp(-1/s)$ for $s>0$ and $b(s)=0$ for $s\leqslant0$, and put $\sigma(s)=\frac{b(s)}{b(s)+b(1-s)}$. For $R>0$ define on $\R^{n+1}\times[-R^2,0]$
\[
 \chi_R(x,t)=\sigma\!\left(2-\frac{4|x|^2}{R^2}\right)
             \sigma\!\left(\frac{4(t+R^2)}{3R^2}\right).
\]
The smooth function $\sigma$ takes values in $[0,1]$, vanishes on $(-\infty,0]$, and equals one on $[1,\infty)$. Thus $\chi_R$ vanishes for $|x|\geqslant R/\sqrt{2}$ or $t=-R^2$, and equals one on $B_{R/2}\times[-R^2/4,0]$.

By direct differentiation, we obtain
\begin{equation}\label{eq:cutoff}
 0\leqslant\chi_R\leqslant1,\quad
 |D\chi_R|\leqslant\frac{C}{R},\quad
 |\partial_t^{\rm amb}\chi_R|\leqslant\frac{C}{R^2},
\end{equation}
where $C$ is independent of $R$.

By \eqref{eq:area}, the space-time volume of the support of $\chi_R$ on the flow is bounded by $C R^{n+2}$.

\begin{prop}\label{prop:pinch}
Let $2\leqslant n\leqslant4$. Every entire translating graph satisfies \eqref{eq:goal}.
\end{prop}

\begin{proof}
Fix $K$ as in Proposition \ref{prop:integral}. By \eqref{eq:power} we have $H\geqslant c|h|^{1/\gamma}$. Hence on $\{w>0\}$,
\[
 0<cK|h|^{1/\gamma-1}\leqslant\theta<1 .
\]
Taking logarithms and using \eqref{eq:G-properties} and the boundedness of $|h|$, we obtain
\[
 |\log\theta|\leqslant C\bigl(1+\bigl|\log |h|\bigr|\bigr),\quad
 w+|G|\leqslant C_\beta w|h|^{-\beta},\quad w\leqslant |h|^p
\]
for each fixed $0<\beta<p$, since $s^\beta(1+|\log s|)$ is bounded on every interval $(0,C]$. On $[-R^2,0]$ take $\chi=\chi_R$ as in \eqref{eq:cutoff} and set $\eta=\chi^4$. Then $|D\eta|^2\leqslant CR^{-2}\chi^6$ and $|\partial_t^{\rm amb}(\eta^2)|\leqslant CR^{-2}\chi^7$. It follows from \eqref{eq:integral} that
\[
 I_R:=\int_{\mathcal M}\chi^8|h|^2w\leqslant C_\beta\int_{\mathcal M} R^{-2}\chi^6 w|h|^{-\beta}.
\]
Set $a=(p-\beta)/(p+2)$. Then $0<a<1$, $8a<6$ and $p(1-a)-\beta=2a$. Since $w\leqslant|h|^p$ and $0\leqslant\chi\leqslant1$, we have
\[
 \chi^6 w|h|^{-\beta}
 \leqslant\chi^{8a}w^a|h|^{p(1-a)-\beta}
 =(\chi^8|h|^2w)^a.
\]
Applying H\"older's inequality on the support of $\chi$ and using its space-time volume bound, we obtain
\[
 I_R\leqslant C_\beta R^{-2}I_R^a(R^{n+2})^{1-a}.
\]
If $I_R>0$, we divide by $I_R^a$ and raise both sides to the power $1/(1-a)$ to obtain
\[
 I_R\leqslant C_\beta R^{n+2-\frac{2(p+2)}{2+\beta}}.
\]
This bound also holds when $I_R=0$. To obtain decay in dimension four after time integration along the translator, we require $2(p+2)/(2+\beta)>5$, or equivalently $\beta<2(p-3)/5$. With $p=61/20$ we may take $\beta=1/100$, which gives $\delta=2(p+2)/(2+\beta)-5=5/201$. Since $\chi=1$ on $B_{R/2}\times[-R^2/4,0]$, it follows that
\begin{equation}\label{eq:cyl-integral}
 \int_{\mathcal M\cap(B_{R/2}\times[-R^2/4,0])}|h|^2w
 \leqslant C R^{n-3-\delta}.
\end{equation}
To obtain decay also in dimension four, we exploit the translation of the hypersurfaces. If $R\geqslant1$, then
\[
 (M\cap B_{R/4})+tV\subset M_t\cap B_{R/2}
 \quad\text{for }-\frac{R}{4}\leqslant t\leqslant0.
\]
Translation preserves the integrand and the area element. Integrating over this time interval of length $R/4$ and using \eqref{eq:cyl-integral}, we obtain
\[
 0\leqslant\int_{M\cap B_{R/4}}|h|^2w\,d\mu
 \leqslant\frac{4}{R}\int_{\mathcal M\cap(B_{R/2}\times[-R^2/4,0])}|h|^2w\leqslant C R^{n-4-\delta}.
\]
Since $n\leqslant4$ and $\delta>0$, the upper bound tends to zero as $R\to\infty$, while the integral on the left is nondecreasing in $R$. Hence it vanishes for every $R$. By continuity $|h|^2w=0$ on $M$, and since $|h|>0$, we have $|h|\leqslant KH$.
\end{proof}

\begin{proof}[Proof of Theorem \ref{thm:analytic}]
The complete translating flow is ancient, of codimension one, and has $H>0$. It has finite entropy by \eqref{eq:gauss}. By Lemma \ref{lem:localbounds} the curvature is bounded, hence has polynomial growth on each time slice. By Proposition~\ref{prop:pinch}, there exists $K>0$ such that $|h|\leqslant KH$ on $M$. By translation invariance, this estimate holds on every time slice. Taking $L=K^2+1$ and $\varepsilon_0=1$, we obtain
\[
 |h|^2\leqslant(L-\varepsilon_0)H^2.
\]
This is the uniform pinching condition in \cite{LeeNaffZhu}. By \cite[Theorem 1.3]{LeeNaffZhu} we have $h\geqslant0$. Consequently, $\sum_i\kappa_i^2\leqslant(\sum_i\kappa_i)^2$, so $|h|\leqslant H$. Finally, \eqref{eq:graph-forms} and $H>0$ imply $D^2u\geqslant0$.
\end{proof}

\medskip
\noindent\textbf{Acknowledgments.} This research was supported by the National Natural Science Foundation of China, Grant Nos.~12471051, 12171423, and 12071424.

\medskip
\noindent\textbf{Disclosure of AI assistance.} ChatGPT (OpenAI) was used as an auxiliary tool in the preparation of this manuscript. The author has independently verified all AI-assisted content and takes full responsibility for the final manuscript.

\end{document}